\documentclass[10pt]{amsart}
\usepackage{amssymb}
\usepackage[skip=6pt,indent=0pt]{parskip}
\DeclareMathOperator{\cf}{cf}
\DeclareMathOperator{\rk}{rk}
\DeclareMathOperator{\cl}{cl}
\DeclareMathOperator{\dom}{dom}
\newtheorem{lemma}{Lemma}

\newtheorem{definition}[lemma]{Definition}
\newtheorem{theorem}[lemma]{Theorem}
\newtheorem{claim}[lemma]{Claim}

\theoremstyle{remark}

\numberwithin{equation}{section}
\begin{document}
\title{A normal linearly Lindel\"{o}f space that is not Lindel\"{o}f}
\author{Todd Eisworth}
\address{Department of Mathematics, Ohio University,
Athens, Ohio 45701}
\email{eisworth@ohio.edu}

\author{Menachem Kojman}
\address{Department of Mathematics, Ben-Gurion University
of the Negev, Beer-Sheva, Israel}
\email{kojman@bgu.ac.il}
\thanks{Todd Eisworth was supported by the National Science Foundation
under Award No.~\mbox{DMS-2402000} and Menachem Kojman by the
United States--Israel Binational Science Foundation (BSF) under
Grant No.~2023707.}
\begin{abstract}
We construct a normal linearly Lindel\"{o}f non-Lindel\"{o}f space assuming the existence of a good scale at $\aleph_\omega$.
\end{abstract}
\maketitle

\section{Introduction}
Recall that a space is \emph{linearly Lindel\"of} if every
linearly ordered open cover has a countable subcover.
In 1990, Mary Ellen Rudin~\cite{R} called attention to the
question of whether there exists a normal linearly Lindel\"of
space that is not Lindel\"of, noting that the problem was
already at least thirty years old and that any such example
would necessarily be a Dowker space. The problem of linear
Lindel\"ofness was subsequently investigated in some depth
by Arhangel'skii and Buzyakova~\cite{AB1,AB2}, who also
considered the question under the additional assumption
of local compactness.

In this paper we give an affirmative answer to Rudin's
question assuming the existence of a good scale at
$\aleph_\omega$. Arguments of Kojman and Lubitch~\cite{KL} show that for a suitable choice of scale, the scale space isolated by Kojman and Shelah~\cite{KS} has countable extent in the box topology but fails to be Lindel\"of in the product topology. 

The key observation is that we can obtain the desired example by equipping this space with a topology intermediate between the product and box topologies.\footnote{A strategy suggested many times by the second author.}  Recent work on generalizations of Rudin's Dowker space~\cite{EKLM,K} provides the tools needed to
establish normality, while the particular form of the basic
open sets allows us to establish linear Lindel\"ofness.

\section{The construction}
We begin with the scale space construction of Kojman and Shelah~\cite{KS} at~$\aleph_\omega$. Thus, assume we have a strictly increasing sequence $\langle \kappa_n:n<\omega\rangle$ of regular cardinals greater than $\aleph_1$ cofinal in~$\aleph_\omega$ that carries a scale $\langle h_\alpha:\alpha<\omega_{\omega+1}\rangle$, and define
$$Y=\{x\in\textstyle{\prod}_{n<\omega}(\kappa_n+1):(\forall n<\omega)\cf(x(n))>\omega\}$$
and
$$S=\{x\in Y:
\sup_{n<\omega}\cf(x(n))<\aleph_\omega
\text{ and }
(\exists\alpha<\omega_{\omega+1})(x=^*h_\alpha)
\}.$$
Finally, for $x\in S$, let $\rk(x)$ denote the unique $\alpha$
such that $x=^*h_\alpha$, and for $\beta<\omega_{\omega+1}$ define
$$S_{\leq\beta}=\{x\in S: \rk(x)\leq\beta\}.$$

The following is a result of Kojman and Lubitch:

\begin{theorem}[\cite{KL}]
\label{KLthm}
If there is a good scale at $\aleph_\omega$, then there is a continuous scale $\vec{h}$ at $\aleph_\omega$ such that the associated scale space $S$ satisfies:
\begin{enumerate}
\item Every subset of $S$ of cardinality $\aleph_1$ has a complete accumulation point in $S$ in the box topology.  In particular, $S$ has countable extent in the box topology.
\item $S$ is not Lindel\"{o}f in the product topology.
\end{enumerate}
\end{theorem}

For the remainder of this paper, we fix an increasing sequence $\langle \kappa_n:n<\omega\rangle$ and scale $\vec{h}$ as in the above theorem.
Let $\Delta$ be the diagonal function in $\prod_{n<\omega}(\kappa_n+1)$  defined by $\Delta(n)=\kappa_n$, and define
$$E_\Delta:=\{h\in Y:h =^* \Delta\},$$
and
$$T = S\cup E_{\Delta}.$$

\begin{lemma}[Box Topology Facts]
\label{boxlem}
Suppose $Y$, $S$ and $T$ are as above, topologized with the box topology. Then
\begin{enumerate}
    \item $Y$ is ultraparacompact.
    
    \item $T$ is the closure of $S$ in $Y$.

    \item $T$ is Lindel\"{o}f, hence normal.

    \item For each $\beta<\omega_{\omega+1}$, the space $S_{\leq\beta}$ is Lindel\"{o}f.

    \item Any two disjoint closed subsets of $S$ have disjoint closures in $T$.
\end{enumerate}
\end{lemma}
\begin{proof}
(1) is essentially due to Rudin~\cite{Rudin}; see Hart~\cite{Hart, HartNotes} for a proof in this setting, and~\cite{EKLM} for a slightly more general result.  Both (2) and (5) follow from~\cite{K} (see Lemma~3.5 and Theorem~3.10).

For (3), note that $T$ is ultraparacompact by (1) and (2), and so every open cover of $T$ has a disjoint clopen refinement.  Since $S$ is dense in $T$, choosing a point of $S$ from each set in this refinement gives a closed discrete subset of $S$, and the result from~\cite{KL} tells us such a set is countable. Finally, (4) follows from (3) as $S_{\leq\beta}$ is closed in $T$.
\end{proof}

Next is the main point: we define a topology on $Y$ that sits between the product and the box topology, and show that the resulting scale space has the properties we want.

\begin{definition}[Main Point]
We let $\tau$ be the topology on $Y$ generated by the product topology together with sets of the form 
$$(g, \Delta]=\{h\in Y: g<h\}$$
where $g$ is in $\prod \kappa_n$. 
\end{definition}

\begin{theorem}
    The space $(S, \tau)$ is normal and linearly Lindel\"{o}f, but not Lindel\"{o}f.
\end{theorem}
\begin{proof}
First, note that part (2) of Theorem~\ref{KLthm} implies that  $(S, \tau)$ is not Lindel\"{o}f because $\tau$ refines the product topology.

Since $\tau$ is coarser than the box topology on $Y$, we know that $(T,\tau)$ is Lindel\"o{f} by (3) of Lemma~\ref{boxlem} and therefore normal since $\tau$ is zero-dimensional.  Moreover, the definition of $\tau$ implies that both $\tau$ and the box topology will induce the same neighborhood filter on any point in $E_\Delta$. From this, we conclude
\begin{equation}
 \label{eqncoincide} A\subseteq S\Longrightarrow \cl_{\tau}(A)\cap E_\Delta =\cl_{\mathrm{box}}(A)\cap E_\Delta.  
\end{equation}

As an immediate corollary of this fact, we see that if $A$ is $\tau$-closed in $S$ then in $T$ its $\tau$-closure and box closure are exactly the same, and this easily implies that $(S,\tau)$ is normal: 
\begin{claim}
    $(S,\tau)$ is normal.
\end{claim}
\begin{proof}
Suppose we are given two disjoint $\tau$-closed subsets of $S$. 
These sets are also closed in the box topology, and so their box closures in $T$ are disjoint by part (5) of Lemma~\ref{boxlem} and are equal to their $\tau$-closures in $T$ by the observation we just made. Since we already showed that $(T,\tau)$ is normal, we are done.
\end{proof}

It remains to prove that $(S,\tau)$ is linearly Lindel\"{o}f.  The proof hinges on the following lemma:

\begin{lemma}
\label{lemlind}
    Every $\tau$-open cover of $S$ has a subcover of cardinality at most~$\aleph_\omega$.
\end{lemma}
\begin{proof}
Suppose $\mathcal{U}$ is a $\tau$-open cover of $S$.  For each $n<\omega$ and function $s\in\prod_{i<n}(\kappa_i+1)$ we choose, if possible, an open set $U_s\in\mathcal{U}$ and function $g_s\in\prod_{i<\omega}\kappa_i$ such that
$$\{x\in S: x\upharpoonright n = s\text{ and }(\forall i\geq n)(x(i)>g_s(i))\}\subseteq U_s.$$
Note that this process will select at most $\aleph_\omega$ members of $\mathcal{U}$.

Next, we define
$$g(i)=\sup\{g_s(i):\dom(s)\leq i\text{ and }g_s\text{ was chosen}\}.$$
Note that $g\in\prod_{i<\omega}\kappa_i$, since for each $i<\omega$ there are fewer than $\kappa_i$ functions under consideration with $\dom(s)\leq i$, and 
$$\dom(s)\leq i\Longrightarrow g_s(i)\leq g(i).$$

We claim that every $x\in S$ with $g<^* x$ is in $U_s$ for some $s$.  Given such an~$x$, there is a function $f\in\prod_{i<\omega}\kappa_i$ and a basic product-open set $V$ such that
$$x\in V\cap (f, \Delta]\cap S\subseteq U$$
for some $U\in \mathcal{U}$.  Choose $n$ large enough so that all the restrictions imposed by $V$ occur below $n$, and $g(i)<x(i)$ whenever $n\leq i$.

Let $s = x\upharpoonright n$. The pair $(U, f)$ tells us that our construction selected $U_s$.  Since
$$g_s(i)\leq g(i)<x(i)$$
whenever $n\leq i$, we conclude $x\in U_s$.

Finally, choose $\beta<\aleph_{\omega+1}$ such that
$g<^*h_\beta$. All points of rank greater than $\beta$
are covered by the sets we have chosen. Since
$S_{\leq\beta}$ is Lindel\"of by part~(4) of
Lemma~\ref{boxlem}, countably many additional members
of $\mathcal U$ suffice to cover the remaining points.
\end{proof}

\begin{claim}
    $(S,\tau)$ is linearly Lindel\"{o}f.
\end{claim}
\begin{proof}
Now suppose by way of contradiction that $\mathcal U$ is a linearly ordered open cover
of $S$ with no countable subcover. By Lemma~\ref{lemlind}, we may assume $|\mathcal{U}|\leq\aleph_\omega$, and so if we choose a point $x_U\in S\setminus U$ for each $U\in\mathcal{U}$, there will be a $\beta<\aleph_{\omega+1}$ such that
$$\{x_U:U\in\mathcal U\}\subseteq S_{\leq\beta}.$$

Since $S_{\leq\beta}$ is Lindel\"of, countably many members of $\mathcal U$ cover it. Since $\mathcal{U}$ is linearly ordered without a countable subcover, there must be a single $V\in\mathcal{U}$ with $S_{\leq\beta}\subseteq V$.  But this is absurd, as it implies $x_V\in V$. 
\end{proof}
\end{proof}

\end{document}